\documentclass[11pt,reqno]{amsart}
\def\YatesRepository{https://github.com/Keshav-Srinivasan-mathematician/yates-problem}
\usepackage[letterpaper,textwidth=6.18in,textheight=8.77in,centering,
            headheight=14pt,headsep=16pt]{geometry}
\usepackage[T1]{fontenc}
\usepackage{lmodern}
\usepackage{amssymb,mathtools,microtype,booktabs,enumitem}
\DeclareMicrotypeSet[expansion]{prose}{encoding=T1,family={rm*,sf*}}
\UseMicrotypeSet[expansion]{prose}
\usepackage[hidelinks,bookmarksnumbered=true,bookmarksdepth=2]{hyperref}
\hypersetup{pdftitle={Resolution of Yates's Problem: minimal degrees without strong minimal covers},
  pdfauthor={Keshav Srinivasan},
  pdfsubject={Computability theory},
  pdfkeywords={Turing degrees, Yates's Problem, minimal degrees, strong minimal covers, cupping, Lean}}
\setlist{leftmargin=2.1em,topsep=4pt,itemsep=2pt,parsep=0pt}
\setlist[enumerate]{label=\textup{(\roman*)},ref=\textup{(\roman*)}}
\newtheorem{theorem}{Theorem}[section]
\newtheorem{proposition}[theorem]{Proposition}
\newtheorem{lemma}[theorem]{Lemma}
\newtheorem{corollary}[theorem]{Corollary}
\theoremstyle{definition}
\newtheorem{definition}[theorem]{Definition}
\numberwithin{equation}{section}
\newcommand{\N}{\omega}
\newcommand{\up}{\upharpoonright}
\newcommand{\T}{\leq_T}
\newcommand{\nT}{\nleq_T}

\newcommand{\zero}{\mathbf{0}}
\newcommand{\ad}{\mathbf{a}}
\newcommand{\bd}{\mathbf{b}}
\newcommand{\cd}{\mathbf{c}}
\newcommand{\dd}{\mathbf{d}}
\newcommand{\HH}{\mathcal{H}}
\newcommand{\WW}{\mathcal{W}}
\newcommand{\LL}{\mathcal{L}}
\newcommand{\RR}{\mathcal{R}}
\newcommand{\CC}{\mathcal{C}}
\newcommand{\DD}{\mathcal{D}}
\newcommand{\AArr}{\mathcal{A}}
\newcommand{\good}{\operatorname{Obey}}
\newcommand{\Fol}{\operatorname{follow}}
\newcommand{\Rt}{\operatorname{route}}
\newcommand{\Tot}{\operatorname{Tot}}
\newcommand{\code}[1]{\textnormal{\texttt{#1}}}
\newcommand{\doi}[2]{\href{https://doi.org/#1}{\emph{#2}}}
\newcommand{\step}[1]{\par\smallskip\noindent\emph{#1.}\enspace}
\title[Resolution of Yates's Problem]
  {Resolution of Yates's Problem:\\ minimal degrees without strong minimal covers}
\author{Keshav Srinivasan}
\address{Department of Mathematical Sciences, Yeshiva University,
  215 Lexington, New York, NY 10016, USA}
\email{ksrinivasan@gwu.edu}
\date{December 15, 2026}

\begin{document}
\lefthyphenmin=2 \righthyphenmin=3
\begin{abstract}
Yates's Problem, one of the oldest open problems in computability
theory, asks whether every minimal Turing degree has a strong minimal
cover. We answer Yates's Problem negatively, by constructing a
hyperimmune-free minimal Turing degree $\ad$ with the cupping property. In particular, $\ad$ has
no strong minimal cover. The construction produces a set $A$ of degree
$\ad$ and an $A$-computable perfect tree on which the paths comparable
with $A$ are precisely the paths of degree $\ad$. Any two distinct paths
together compute $A$. The main step is to arrange that a new
truth-table choice of directions codes $A$ along the resulting path,
while preserving the ability to diagonalize on the other paths.
For any prescribed $\dd\geq\zero''$ we can arrange
$\ad''=\ad\vee\zero''=\dd$. We give an end-to-end formalization of this proof
in Lean with no extra axioms.
\end{abstract}
\maketitle

\section{Introduction}\label{sec:intro}

We settle one of the oldest open problems in computability theory.
Yates's Problem, which Ishmukhametov \cite[p.~81]{Ish} dates to 1970,
arose from the study of initial segments of the Turing degrees
\cite{LewisSurvey,Yates}. Given a two-element initial segment, can one
always extend it to a three-element chain that is itself an initial
segment?

A degree $\ad$ is \emph{minimal} if $\zero$ is its only strict predecessor. A \emph{strong minimal cover} of
$\ad$ is a degree $\bd>\ad$ such that
\[
             \{\cd:\cd<\bd\}=\{\cd:\cd\leq\ad\}.
\]
In these terms, Yates's Problem \cite[Question~1.1]{LewisSurvey}
asks whether every minimal degree has a strong minimal cover. We give
a negative answer.

A degree $\ad$ has the \emph{cupping property} if for each $\bd>\ad$
there is a $\cd<\bd$ with $\ad\vee\cd=\bd$. Such a $\cd$ is necessarily
incomparable with $\ad$, so its existence precludes $\bd$ from being a
strong minimal cover. A degree is \emph{hyperimmune-free} if every
total numerical function of degree below or equal to it has a
computable upper bound.

\begin{theorem}\label{thm:main}
There is a hyperimmune-free minimal Turing degree with the cupping
property. Consequently, some minimal Turing degree has no strong
minimal cover.
\end{theorem}

In fact we obtain the following control over the second jump.

\begin{theorem}\label{thm:jump}
For every $\dd\geq\zero''$ there is a degree $\ad$ as in
Theorem~\ref{thm:main} such that
\[
                       \ad''=\ad\vee\zero''=\dd.
\]
In particular, the example can be chosen low$_2$.
\end{theorem}

Spector \cite{Spector} raised the more general problem of characterizing
the degrees with strong minimal covers. Lewis
\cite[Theorem~4.3]{LewisHIF} proved that every hyperimmune-free degree
which is not fixed-point-free has a strong minimal cover. A degree is \emph{fixed-point-free} if it computes a
total function $g$ such that $\varphi_{g(e)}\ne\varphi_e$ for every
$e$, in a standard numbering of the partial computable functions.
Kumabe and Lewis \cite{KL} constructed a fixed-point-free minimal
degree. Cai, Greenberg and McInerney \cite[\S3]{CGM} constructed a
minimal degree which computes a diagonally nonrecursive function and
has a strong minimal cover. We prove directly in Section~\ref{sec:further}
that our example also computes a diagonally nonrecursive function.
Thus both possibilities for strong minimal covers occur among such
minimal degrees.

\subsection*{The idea of the proof}
For now, a perfect tree is a nonempty, downward closed subset of $2^{<\N}$ in which each node has two
incompatible extensions. A familiar way to cup a set $A$ to a set $B>_T A$ is to use the bits
of $B$ to choose left or right at successive splits of an $A$-computable perfect tree
$T$ \cite[\S6]{LP}. If $Y$ is the path so obtained, then
\begin{equation}\label{eq:join}
                        A\oplus Y\equiv_T B.
\end{equation}
Indeed, knowing the tree and the path, one can read off every
direction. It suffices to ensure that $Y$ does not compute $A$.

For a minimal degree there is a difficulty with this plan. By a theorem
of Lewis \cite{LewisTree}, if $A$ has minimal degree, every
$A$-computable perfect tree has a path of degree $\deg_T(A)$. Thus we cannot
exclude the entire cone above $A$ from $[T]$. Fortunately,
\eqref{eq:join} already implies $Y\nT A$. Hence it suffices to construct
a tree $T_A$ on which
\begin{equation}\label{eq:comparable}
           A\T Y\quad\Longrightarrow\quad Y\T A
           \qquad (Y\in[T_A]).
\end{equation}
The paths of degree $\deg_T(A)$ will be dense in $[T_A]$. They also
play a role in establishing minimality.

We construct $A$ as an infinite sequence of rows of labels for the
edges of a full binary tree. An \emph{address} $D\in 2^\N$ specifies the
successive directions, and $\Fol(A,D)$ is the sequence of labels read
along the way. The address of a label path $Y$ is denoted by
$\Rt(A,Y)$. We code sequences over computably given finite alphabets
by binary reals using fixed computable field lengths. We freely pass
between the two presentations. In particular $A$ can also be regarded
as a set of natural numbers.

A \emph{truth-table map} is given by a computable sequence of finite
tables, one per output coordinate, with a computable bound on the
input prefix used by each table. For a hyperimmune-free $A$, every
set $W\T A$ has the form $p(A)$ for such a map. To see this, bound the
running time of the reduction on $A$ by a computable function and use
a default output on timeout. Unfolding the finitely many computations
gives the tables.

In addition to noncomputability and hyperimmune-freeness, we arrange
three properties of the assignment $A$.
\begin{enumerate}[label=\textup{(\Alph*)},ref=\textup{(\Alph*)}]
\item\label{req:recover} \emph{Recovery.} For every truth-table map $p$
into $2^\N$, $A\T\Fol(A,p(A))$.
\item\label{req:fiber} \emph{Common paths.} For every truth-table map $p$
into $2^\N$, if $W=p(A)$ is noncomputable,
there is an effectively closed class $P$ of legal assignments containing
$A$ such that any two members of $P$ with the same $p$-value have a
common label path.
\item\label{req:exclude} \emph{Exclusion.} Every path of $T_A$ which
computes $A$ is computable from $A$.
\end{enumerate}

Suppose $\zero<\deg_T(W)<\deg_T(A)$. Apply \ref{req:fiber} to a
truth-table reduction of $W$ to $A$. The fiber of $W$ in $P$ is
effectively closed relative to $W$. If it is a singleton, $W$ computes
$A$. Otherwise the incidence conditions on our labels will imply
that the whole fiber has a unique common path, computable from $W$.
Its address is computable from $A$, so \ref{req:recover} again gives
$A\T W$. This proves minimality. Property~\ref{req:exclude} gives
cupping by \eqref{eq:join}.

\subsection*{How the requirements coexist}
The source of information available to an individual path is a
single label in each row. We choose the labels so that any two of them
in one row determine all preceding rows. We can also arrange, on
selected levels, that even one label determines the preceding rows
when the path follows a designated truth-table address. Elsewhere we
use an auxiliary integer in the row to diagonalize against proposed
computations from a single path.

The difficulty is that a new address can depend on arbitrarily late
rows. A finite history determines only an initial segment of the
address, and earlier requirements may already restrict the class of
assignments. We work with finite intervals of levels, called blocks.
At each starting word we specify which sets of endpoints we can
require \emph{all} its descendants to enter. These families of
requests compose when adjacent blocks are joined. A closed class has
\emph{room} if it meets every admissible finite refinement.

Section~\ref{sec:activate} proves the key extension lemma. If coding a
new address failed on every tail, we could choose many disjoint
intervals witnessing failure. We form one block in which a continuation
need only realize \emph{one} of these failures. A counting argument
lets us choose the interval after seeing all the requests at a
history. The resulting block is admissible under the old rules, yet
its set of continuations misses the entire closed class. This
contradicts room. The other two main steps are the separation of
equal-output fibers in Section~\ref{sec:separate} and diagonalization
on paths in Section~\ref{sec:marker}. We assemble the construction in
Section~\ref{sec:assembly}. Section~\ref{sec:further} gives the
consequences for perfect trees and the second jump, and
Section~\ref{sec:lean} describes the formalization.

\section{Labels, histories and common paths}\label{sec:labels}

At depth $n$ the edges are indexed by the strings in $2^{n+1}$.
Write $d_n=2^{n+1}$. A row consists of an ordered $d_n$-tuple of
distinct labels from a finite alphabet $Q_n$, together with a
\emph{marker}
\[
                 z_n\in Z_n=\{0,\ldots,(n+1)(2^n+1)\}.
\]
The marker is visible to the assignment. A path sees only the edge
labels. For a row sequence $A$, we write $A\up n$ for its first $n$
rows, and $z_n(A)$ for its marker at row $n$. A word of length $n$
is an element of $\WW_n=\prod_{m<n}Q_m$.

The finite set $\HH_n$ of possible histories of length $n$ is known
when we choose row $n$. Initially $\HH_0=\{\varnothing\}$. We make a
finite list of tuples for row $n$, each tagged by a history in
$\HH_n$. The set $\HH_{n+1}$ consists of all histories in $\HH_n$
extended by any listed tuple with any marker. An extension is
\emph{legal} at row $n$ if the tag of its tuple is the actual history
of length $n$. We keep histories with incorrect earlier tags in
$\HH_{n+1}$, since our finite arguments will work above every starting
history. An assignment is legal if all its rows are legal.

Write $V(h)\subseteq\WW_n$ for the $2^n$ words obtained by following
the addresses of length $n$ in $h\in\HH_n$. Each word in $V(h)$
has a unique address there. The paths of $T_A$ are the sequences
$Y$ with $Y\up n\in V(A\up n)$ for all $n$. Replacing labels by
their binary codes and inserting all intermediate prefixes gives a
perfect binary tree computable in $A$. Both $\Fol$ and $\Rt$ are
computable from their indicated arguments.

\subsection*{Finite incidence}
We use the following finite construction at each level. In speaking of
intersections, we identify a tuple with its set of entries. A box is an
ordered product of subsets of the alphabet.

\begin{lemma}\label{lem:sparse}
Let $H,R\geq1$ and $d\geq2$ be integers. There are arbitrarily large
integers $a$ for which an alphabet of size $q=Ra$ admits a list of
ordered $d$-tuples of distinct labels, each carrying one of $H$ tags,
with the following properties.
\begin{enumerate}
\item\label{inc:pair} Distinct entries of the list have at most one label in common.
\item\label{inc:triple} Three distinct entries cannot meet pairwise in
three distinct labels.
\item\label{inc:box} For every tag and every box whose sides have
size at least $a$, some tuple with that tag lies in the box.
\end{enumerate}
The data can be found computably from $H,R,d$ and a lower bound on $a$.
\end{lemma}

\begin{proof}
Put
\[
       P=(H+1)(2R)^d,\qquad \Delta=4RP(d+H+1)d+1.
\]
Choose $M>d(1+(\Delta d)^2)$ as large as desired and put
$a=4M$, $q=4RM$, $L=(d+H+1)q$. There are at most
$H2^{dq}<2^L$ tagged boxes to hit. We add at most $PL$ tuples,
keeping the number of occurrences of each label at most $\Delta$.

Join two distinct labels in a graph if they have occurred together
in some previous tuple. Its maximum degree is at most $\Delta d$.
A closed ball of radius two has size at most $1+(\Delta d)^2$.
At most $PLd/\Delta\leq M$ labels have already occurred $\Delta$
times. When constructing a new tuple, exclude these labels and the
closed balls of radius two about coordinates already chosen for the
tuple. Fewer than $2M$ labels are excluded at any step. In particular
the new coordinates are distinct. Two of them cannot occur in one
old tuple, or even in two old tuples that meet. This preserves both
\ref{inc:pair} and \ref{inc:triple}.

If boxes remain, choose a tag occurring on at least $1/H$ of the
unhit boxes. Among the boxes of this tag still consistent with the
coordinates chosen so far, each offers at least $2M$ permitted labels
at the next coordinate. Counting incidences between boxes and labels
gives a permitted label retaining at least $2M/q=1/(2R)$ of these
boxes. The completed tuple therefore hits at least $1/P$ of all
remaining boxes. Since $(1-1/P)^P\leq 1/2$, every $P$ steps at least
halve their number. After $PL$ steps none remain. All choices can be
made by finite search.
\end{proof}

Use the lemma with $H=H_n=|\HH_n|$ and $d=d_n$. We specify $R=R_n$
in Section~\ref{sec:blocks} and denote the corresponding side size by
$a_n$. Thus $|Q_n|=R_na_n$. The tag of a listed tuple is unique by
\ref{inc:pair}. All row alphabets and history sets are uniformly computable.

\subsection*{Intersection of trees}
We use effective compactness throughout. In a product of uniformly
computable nonempty finite sets, emptiness of an effectively closed
class is a c.e.\ condition on its index. Enumerate the basic cylinders
in its open complement until finitely many cover the product. Coverage
is decidable by passing to a common length. This argument relativizes,
also for finite products of such spaces. In particular, the unique
member of a singleton effectively closed relative to $W$ is computable
from $W$, by ruling out the other prefixes at each length.

\begin{lemma}\label{lem:pair}
Any two distinct paths of a legal assignment $A$ together compute $A$.
Two distinct legal assignments share at most one path.
\end{lemma}
\begin{proof}
After the first disagreement the paths use different labels at every
row. The two labels at row $n$ determine its listed tuple by
Lemma~\ref{lem:sparse}\ref{inc:pair}, hence its tag $A\up n$.
For any desired row, search for a later disagreement and read the
tag. The same decoding works in every legal assignment containing both
paths.
\end{proof}

\begin{lemma}\label{lem:common}
Let $P$ be a family of at least two legal assignments whose trees
meet pairwise in a path. There is a unique path common to the whole
family. If $P$ is effectively closed relative to $W$, this path is
computable from $W$.
\end{lemma}
\begin{proof}
For three distinct members, consider their three pairwise common
paths. If two coincide, all three coincide by Lemma~\ref{lem:pair}.
Otherwise, at a sufficiently late row the three histories are distinct
and the three intersection labels are distinct. Indeed, each pair of
paths belongs to one tree and has already disagreed there. The three
tuples have different tags, contradicting
Lemma~\ref{lem:sparse}\ref{inc:triple}. Fixing two members now proves
the assertion for an arbitrary family.

Fix a length $r$ at which two members differ. The triples $(X,X',Y)$
with $X,X'\in P$, $X\up r\ne X'\up r$ and $Y\in[T_X]\cap[T_{X'}]$
form a nonempty effectively closed class relative to $W$. Its path
coordinate has just one possible value. Emptiness tests on triples
with a prescribed path prefix compute this value from $W$. The integer
$r$ is a finite parameter in the reduction.
\end{proof}

\section{Families of requests}\label{sec:requests}

Fix $r<t$ and $w\in\WW_r$. Write
$\Omega_{w,t}=\{v\in\WW_t:w\preceq v\}$, where $\preceq$ denotes
initial segment. For $U\subseteq\Omega_{w,t}$ and $w\preceq v$ write
$U_v=U\cap\Omega_{v,t}$. A \emph{request} $U$ at $w$ asks for a
continuation in which every descendant of $w$ at depth $t$ belongs to
$U$. Which requests must be met will depend on what we know about the
address of $w$.

\subsection*{Covering numbers}
On a nonempty finite space $\Omega$, a \emph{family} $\LL$ is an
upward closed collection of subsets containing $\Omega$ and omitting
$\varnothing$. Its members are \emph{positive}. The other subsets are
\emph{small}. Define
\[
 \mu_{\LL}(U)=\min\{m:U\text{ is covered by }m\text{ small sets}\},
 \qquad N(\LL)=\mu_{\LL}(\Omega).
\]
The empty set has value zero and the minimum of the empty collection
is $+\infty$. The function $\mu_{\LL}$ is monotone and subadditive.
In particular, $U$ is positive exactly when $\mu_{\LL}(U)\geq2$.

For a reference family $\RR$ and $1\leq b<N(\RR)$, set
\[
           \CC_b(\RR)=
           \{U:\mu_{\RR}(\Omega\setminus U)\leq b\}.
\]
Call these requests \emph{co-large} with parameter $b$. They are
especially useful because the intersection of $m$ of them is co-large
with parameter $mb$ whenever $mb<N(\RR)$. We will repeatedly use
\begin{equation}\label{eq:filter}
  \LL\subseteq\RR,\quad N(\LL)>b+1
             \quad\Longrightarrow\quad \CC_b(\RR)\subseteq\LL .
\end{equation}
Every $\RR$-small set is $\LL$-small. If $U\in\CC_b(\RR)$ were
$\LL$-small, $U$ and a cover of its complement would contradict the
bound on $N(\LL)$.

\subsection*{Composition}
An \emph{array} $\LL$ on $[r,t)$ gives a family $\LL_w$ on
$\Omega_{w,t}$ for each $w\in\WW_r$. We use inclusions, bounds on
$N$, and the operation $\CC_b$ pointwise on arrays. For successive
intervals $[r,u)$ and $[u,t)$, define
\begin{equation}\label{eq:compose}
 U\in(\LL*\mathcal M)_w
 \quad\Longleftrightarrow\quad
 \{v\in\Omega_{w,u}:U_v\in\mathcal M_v\}\in\LL_w.
\end{equation}
The set on the right is the \emph{predecessor set} of $U$ for the
second array. A request in the composition can thus be implemented
in two steps. First require all descendants at depth $u$ to be in
the predecessor set. Then require the section $U_v$ at each word $v$
actually reached. Substitution shows that composition is associative
and monotone in both arguments.

\begin{lemma}\label{lem:compose}
For arrays on successive intervals the following hold.
\begin{enumerate}
\item\label{comp:size} If every family in every array has covering
number at least $K$, then so does every family in their composition.
\item\label{comp:co} For reference arrays $\RR,\RR'$ with covering
numbers greater than $b$,
\[
              \CC_b(\RR*\RR')\subseteq
                        \CC_b(\RR)*\CC_b(\RR').
\]
The same inclusion holds for any finite number of factors.
\end{enumerate}
\end{lemma}
\begin{proof}
It suffices to treat two intervals. Given a cover of $\Omega_{w,t}$
by fewer than $K$ sets, their sections cover $\Omega_{v,t}$ for each $v\in\Omega_{w,u}$. At each such $v$ some section is positive. The predecessor
sets therefore cover $\Omega_{w,u}$ and one is positive.

For the second assertion cover the complement of $U$ by at most $b$
sets small for $\RR*\RR'$. Their predecessor sets are $\RR_w$-small.
Outside the union of these predecessor sets, the complement of $U_v$
is covered by at most $b$ sets small for $\RR'_v$. Thus the intermediate
words where $U_v\in\CC_b(\RR'_v)$ form a member of $\CC_b(\RR_w)$.
\end{proof}

\section{Blocks and guides}\label{sec:blocks}

We now specify which products of requests must be met above a given
history. The ordinary family at a word is shared by all histories
containing that word. This is what allows us to control a computation
which sees only the word. When its address agrees with a previously
chosen truth-table map, we may restrict the requests to co-large ones.
This leaves enough freedom to put the entire history into a single
label.

\subsection*{Guides}
A \emph{guide} is a truth-table map $p_i$ into $2^\N$ together with
a cutoff $\lambda_i$. A finite ordered list of guides will be in
effect on a tail of the levels. For $h\in\HH_n$ let $\rho_i(n)$ be
the greatest $\ell\leq n$ such that the first $\ell$ output bits of
$p_i$ use only the first $n$ rows. These computable lengths increase
weakly to infinity. The expression $p_i(h)\up\ell$ is meaningful
whenever $\ell\leq\rho_i(n)$. We start the tail late enough that
$\rho_j(n)\geq\lambda_i$ for every $j\leq i$ in the list.

At $h$ the guide $i$ is \emph{enabled} if
\[
        p_i(h)\up\lambda_i\ne p_j(h)\up\lambda_i
                    \qquad\text{for all }j<i.
\]
This test includes all earlier guides, even disabled ones. A word
$w\in V(h)$ is \emph{special for $i$} at $h$ if $i$ is enabled and
the address of $w$ agrees with $p_i(h)$ through length $\rho_i(n)$.
Other words in $V(h)$ are \emph{ordinary} at $h$.

A word can be special for at most one guide, since two matches would
contradict the enabling test of the later guide. With a fixed list,
enabled status persists on extension and a mismatch cannot disappear.
Consequently,
\begin{equation}\label{eq:permanent}
 \begin{gathered}
 \text{descendants of an ordinary word stay ordinary,}\\
 \text{descendants of a word special for $i$ are ordinary or special for $i$.}
 \end{gathered}
\end{equation}
Both assertions hold on \emph{all} histories. On the closed class
under construction every guide will be enabled.

\subsection*{Parameters}
Each block starting at $n$ has a grade $k$ with $0\leq k\leq G_n$.
Deciding a finite coloring costs one grade. We allow a decision for
each pair of histories in Section~\ref{sec:separate}. Put
\[
 G_n=H_n^2+1,\qquad D_n=8H_n,\qquad F_n=(|Z_n|+1)^{n+1}.
\]
Here $D_n$ bounds the number of tests in the coloring argument and
$F_n$ bounds the number of prediction vectors in Section~\ref{sec:marker}.
The parameters $b_{n,k}$ and $B_{n,k}$ control co-large requests and
ordinary covering numbers, respectively. Set $b_{0,0}=2$,
$b_{n+1,0}=B_{n,G_n}+2$, and put
\begin{align}
  b_{n,k}&=8^k b_{n,0},\qquad B_{n,0}=4b_{n,0}+4,\notag\\
  B_{n,k}&\geq\max\big\{4b_{n,k}+4,\ F_nB_{n,k-1}+2,\
                     2B_{n,k-1}^{\,2^{D_n}}\big\}
                     \qquad (1\leq k\leq G_n).\label{eq:grades}
\end{align}
Choose these integers computably. The important feature across levels
is that the least $b$ at a later level exceeds even the largest $B$
at the earlier level.

We can now finish the choice of alphabets. At row $n$ put $b=b_{n,G_n}$
and $B=B_{n,G_n}$. Choose
$R_n\geq\max\{B,H_n(b+1)\}$ and use Lemma~\ref{lem:sparse} with this
ratio. Fix a computable map
\begin{equation}\label{eq:pi}
  \pi_n:Q_n\longrightarrow\HH_n,\qquad
  |\pi_n^{-1}(h)|\geq(b+1)a_n\quad(h\in\HH_n).
\end{equation}
This is possible since $|Q_n|=R_na_n$. Only the earlier rows enter
the definition of $H_n$, so the recursion is well founded.

\begin{definition}\label{def:state}
A \emph{block} $X$ of grade $k$ on $[r,t)$ for the current list of
guides consists of the following finite data.
\begin{enumerate}
\item An ordinary array $\LL$ with $N(\LL_w)\geq B_{r,k}$ for every
$w\in\WW_r$.
\item For each guide $i$, a reference array $\RR_i$ with
$\LL\subseteq\RR_i$.
\item For each $h\in\HH_r$, a set $E_h$ of histories in $\HH_t$
extending $h$ and legal at all rows in $[r,t)$.
\end{enumerate}
The allowed requests at $w\in V(h)$ are
\begin{equation}\label{eq:requests}
 \mathcal B_{h,w}=
 \begin{cases}
    \LL_w & \text{if $w$ is ordinary at $h$},\\
    \CC_{b_{r,k}}(\RR_{i,w})&\text{if $w$ is special for $i$ at $h$}.
 \end{cases}
\end{equation}
We require the \emph{product condition}. For every $h$ and every
choice of $U_w\in\mathcal B_{h,w}$ for $w\in V(h)$, there is one
$x\in E_h$ such that
\begin{equation}\label{eq:product}
            V(x)\cap\Omega_{w,t}\subseteq U_w
                        \qquad\text{for every }w\in V(h).
\end{equation}
\end{definition}

The sets $E_h$ are nonempty, by taking all requests to be full.
Every allowed request belongs to $\LL_w$ by \eqref{eq:filter}. We
write $E_h(X)$ when we need to indicate the block. An assignment $A$
\emph{obeys} $X$ if $A\up t\in E_{A\up r}(X)$. Write $\good(X)$ for
this clopen set. All the block tests are decidable on finite data.

\subsection*{Fresh levels}
The \emph{fresh} block at $n$ is the one-row block $[n,n+1)$ of
grade $G_n$ with all legal extensions allowed. Identify the possible
children of each word with $Q_n$. Take $\LL_w$ to consist of sets of
size at least $a_n$ and every reference array to equal $\LL$. The
covering numbers are at least $R_n$. For each word, use its request
as the side of a box for both outgoing edges. The box property gives
\eqref{eq:product}.

\begin{lemma}\label{lem:fresh}
At a fresh level one may prescribe the marker separately for each
history $h$. At the same time one may require both labels $y$ above
each special word at $h$ to satisfy
\begin{equation}\label{eq:code}
                             \pi_n(y)=h .
\end{equation}
The resulting block satisfies the product condition at full grade.
\end{lemma}
\begin{proof}
At a special word the complement of a request is covered by at most
$b_{n,G_n}$ sets of size less than $a_n$. Intersecting the request
with $\pi_n^{-1}(h)$ therefore leaves at least $a_n$ labels by
\eqref{eq:pi}. Use these smaller sides for the special words in the
box argument. The choice of the marker is independent of the tuple.
\end{proof}

\subsection*{Composition and refinement}
For successive blocks $X$ on $[r,u)$ and $Y$ on $[u,t)$ with the same
guide list, define $X*Y$ by composing the ordinary arrays and each
pair of corresponding reference arrays. Give it the grade of $X$ and
put
\[
            E_h(X*Y)=\bigcup_{v\in E_h(X)} E_v(Y).
\]
Here $v$ ranges over intermediate histories.

\begin{lemma}\label{lem:blockcomp}
The composition is a block. Its grade may be decreased arbitrarily.
\end{lemma}
\begin{proof}
Let $k$ be the grade of $X$. Lemma~\ref{lem:compose}\ref{comp:size} and the increase of thresholds
across levels give the covering bound. For an ordinary starting word,
use the predecessor set in \eqref{eq:compose}. Every intermediate
descendant stays ordinary by \eqref{eq:permanent}. For a word special
for $i$, use Lemma~\ref{lem:compose}\ref{comp:co} with the reference
arrays for $i$ and the starting parameter $b=b_{r,k}$. It gives a
co-large predecessor request and co-large sections with parameter $b$
on the words it selects. Such a section is allowed if the word
remains special for $i$, since the new parameter is at least $b$.
If the word becomes ordinary, \eqref{eq:filter} applies.

Now apply the product condition for $X$ to all the predecessor requests
at once. At the resulting history each word has its required section
available. The product condition for $Y$ meets them simultaneously.
Decreasing the grade weakens the covering bound and reduces the set
of requests at special words.
\end{proof}

A \emph{refinement} of a block is a block on the same interval, with
the same list of guides, in which the grade may decrease, each
ordinary family and each $E_h$ may shrink, and every reference array
is unchanged. We also call a refinement of the composite of a finite
run of blocks a refinement of that run. Composing refinements gives
a refinement of the composition by monotonicity. In particular,
successive refinements are transitive.

It is essential that a reference array be retained exactly under
refinement. Shrinking an ordinary family reduces the obligations of
the product condition. Shrinking a reference family makes more sets
small and can \emph{increase} the collection of co-large requests.
When we pass to a longer interval the reference arrays change only
by composition.

\section{Deciding colors and merging refinements}\label{sec:color}

The next two lemmas allow us to separate histories by computations on
the assignment. The first makes a finite observation constant above
each history, with the value allowed to depend on the history. The
second lets us combine two such choices when the histories have no
word in common.

\begin{lemma}[Color decision]\label{lem:color}
Let $X$ be a block on $[r,t)$ of grade $k>0$. Color its allowed
extensions with at most eight colors. There is a refinement of grade
$k-1$ on which the color is constant above each $h\in\HH_r$.
\end{lemma}

\begin{proof}
Write $\mu_w=\mu_{\LL_w}$ for the covering functions of $X$ and put $B=B_{r,k-1}$. Keep sets $S_w\subseteq\Omega_{w,t}$ for all
$w\in\WW_r$ and a common integer $e$. Initially each $S_w$ is the
whole space and $e=2$. For each history in turn, test the colors until
one succeeds. There are at most $D_r=8H_r$ tests. With $d$ tests
still available, maintain
\begin{equation}\label{eq:reservoir}
                   \mu_w(S_w)\ \geq\ e B^{2^d}
                   \qquad(w\in\WW_r).
\end{equation}
The initial inequality follows from \eqref{eq:grades}.

For a test with $d\geq1$ put $u=eB^{2^{d-1}}$. At the history $h$
ask whether extensions of the given color meet every product with
\begin{itemize}
\item $U_w\subseteq S_w$ and $\mu_w(U_w)\geq u$ at ordinary words,
\item $U_w\in\CC_{b_{r,k-1}}(\RR_{i,w})$ at words special for $i$.
\end{itemize}
If the answer is yes, choose this color at $h$ and raise $e$ to $u$.
If the answer is no, take a witnessing product. Replace the $S_w$
for its ordinary words by the corresponding $U_w$, and record its
requests at special words. Leave $e$ unchanged. In either case
\eqref{eq:reservoir} holds with $d-1$ tests available. The sets $S_w$
only shrink and $e$ only increases.

If all colors failed at some $h$, request the current $S_w$ at its
ordinary words. They are positive for the original families. At
each special word intersect the recorded requests for this history.
There are at most eight and $8b_{r,k-1}=b_{r,k}$, so the intersection
is allowed at the original grade. The original product condition
supplies an extension. Whatever its color, it meets the product
witnessing failure of that color, a contradiction.

At the end set
\[
              \LL'_w=\{U:\mu_w(U\cap S_w)\geq e\}.
\]
This is a subfamily of $\LL_w$ since $e\geq2$. Its covering number
is at least $B$. Indeed, a cover by fewer than $B$ sets small for
$\LL'_w$ would cover $S_w$ by fewer than $eB$ sets small for $\LL_w$,
contrary to \eqref{eq:reservoir}. Keep the original references and
retain at each history precisely the extensions of its chosen color.
Intersecting the final ordinary requests with $S_w$ gives requests
that passed the successful test there. This proves the product
condition at grade $k-1$.
\end{proof}

If an observation uses more rows than the block supplies, we may
first compose with as many subsequent blocks as necessary. The cost
is still one grade at the starting level.

\begin{lemma}[Merging]\label{lem:merge}
Let $X_0,X_1$ be refinements of the same block $X$ on $[r,t)$,
both of grade $k$. Suppose $h_0,h_1\in\HH_r$ satisfy
$V(h_0)\cap V(h_1)=\varnothing$. There is a refinement $Y$ of $X$
of grade $k$ with $E_{h_i}(Y)=E_{h_i}(X_i)$ for $i=0,1$.
\end{lemma}
\begin{proof}
Use the ordinary families of $X_0$ on $V(h_0)$ and those of $X_1$
elsewhere. The reference arrays are common to all three blocks.
Use the specified extensions at $h_0,h_1$ and all the extensions of
$X$ elsewhere. The products at $h_i$ agree exactly with those of
$X_i$ by disjointness. At any other history every new request was
allowed in $X$.
\end{proof}

\section{Closed classes with room}\label{sec:room}

A \emph{grid} $S$ consists of a fixed finite list of guides, a
computable increasing sequence of boundaries $r_0<r_1<\cdots$ and
a uniformly computable block on each $[r_i,r_{i+1})$. We require the
enabling tests to be available from $r_0$ on, and infinitely many
of the blocks to be fresh. Freshness is a finite test, so fresh
levels can be found computably. We may specify an infinite computable
subset of them for subsequent use. Write $\good(S)$ for the
effectively closed class of assignments obeying all its blocks.

A \emph{demand} on $S$ is a single block refining the composition on
a nonempty interval of consecutive blocks of $S$. For finitely many
disjoint demands we may fill any gaps by unchanged blocks and compose.
The result is one demand imposing all the original ones.

\begin{definition}\label{def:room}
A closed class $P$ has \emph{room} for $S$ if
\begin{equation}\label{eq:room}
                    P\cap\good(X)\ne\varnothing
                    \qquad\text{for every demand $X$ on $S$}.
\end{equation}
A \emph{condition} $(P,S)$ consists of a grid and an effectively closed
class $P$ of legal assignments with room for $S$ such that
$P\subseteq\good(S)$.
\end{definition}

The inclusion in $\good(S)$ is a separate requirement. When testing
room for a new grid we ask only for obedience on the interval of
the demand under consideration. This distinction will be important
when a guide is added.

Initially the guide list is empty, all levels are fresh and $P$ is
the class of legal assignments. To realize a demand, take legal rows
up to its start, use the product condition with full requests, and
continue with legal rows. Thus we have a condition. Throughout the
construction we pass to smaller closed classes. A condition needs to
describe only the current tail of the grid, since all earlier
restrictions on assignments are retained in the class.

\begin{lemma}[Passing to a new grid]\label{lem:obey}
Suppose $P$ is an effectively closed class of legal assignments with
room for a grid $S$. Then $(P\cap\good(S),S)$ is a condition.
Moreover, if $S'$ is any grid obtained from a tail of $S$ by
refining successive finite runs with the same guide list, then
$(P\cap\good(S'),S')$ is a condition.
\end{lemma}
\begin{proof}
For a demand $X$ on $S$, pad it with the unchanged blocks from the
first boundary up to its start and from its end to an arbitrarily
late boundary. Room gives a member of $P$ obeying the padded demand.
Compactness gives a member obeying $X$ and every block of $S$.
For the second assertion every demand on $S'$ is a demand on $S$
by transitivity. Apply the first assertion to $S'$.
\end{proof}

In particular, we may impose a finite demand and then work on the
tail beyond it. We may also impose a computable sequence of disjoint
demands, provided infinitely many fresh levels are left. In the
latter use we will always choose the next interval beyond one more
unused fresh level. Taking the demands together with the intervening
unchanged blocks gives the required computable grid.

\begin{lemma}[Closed decisions]\label{lem:closed}
Given a condition $(P,S)$ and an effectively closed property $C$,
we may pass to a condition whose class is contained in $P\cap C$
or in $P\setminus C$, with the same guide list.
\end{lemma}
\begin{proof}
If $P\cap C$ has room, take it. Otherwise some demand has no
realization in $P\cap C$. Imposing this demand by
Lemma~\ref{lem:obey} gives the second alternative.
\end{proof}

For example, equality of two truth-table outputs is effectively
closed. If we decide against equality, compactness gives a single
finite length at which the outputs differ on the entire new class.

\subsection*{Bounding computations}
Fix a standard enumeration $(\Phi_e)$ of the partial numerical oracle
programs. We use convergent finite computations with their times and
uses. We may require a computation witnessed at stage $s$ to have run
for at most $s$ steps and to have used only the first $s$ oracle
coordinates. Every convergent computation is witnessed at some such
stage, and the witness persists at later stages.

\begin{lemma}[Bounding]\label{lem:bound}
For each program $\Psi$ we may shrink the class, keeping the same
guide list, to obtain a condition on whose class either $\Psi$ diverges at a fixed input, or there is a computable
function $g$ such that $\Psi^X(m)$ converges by stage $g(m)$ for
every member $X$ and every $m$.
\end{lemma}
\begin{proof}
Let $(P,S)$ be the current condition. If for some $m$ the closed class
$P\cap\{X:\Psi^X(m)\uparrow\}$ has room for some tail of $S$, take
that class and tail.

Otherwise, for every $m$ and every starting boundary there is a
demand $U$ on the corresponding tail such that $\Psi^X(m)$ converges
on $P\cap\good(U)$. By compactness there is a uniform stage bound
there. Search for $U$ and a bound together. Admissibility of a given
demand is decidable, and failure of convergence by a given stage is
clopen. Thus emptiness of the class of exceptions is c.e., uniformly
in the candidate data.

Make these searches successively for $m=0,1,\ldots$, starting each
after all earlier demands and skipping a fresh level each time.
Each search uses the original $P$ and $S$, so the demands and bounds
are computable in this case. Apply Lemma~\ref{lem:obey} to impose all
of them. The bounds also give computable bounds on output values by
taking maxima over the finitely many possible bounded simulations.
\end{proof}

\section{Adding a guide}\label{sec:activate}

The next proposition supplies recovery. The closed class $P$ may
already encode infinitely many restrictions. Even if a coding rule
passes every local block test, we must still prove that imposing it
leaves room.

\begin{proposition}[Activation]\label{prop:activate}
Let $(P,S)$ be a condition and let $p$ be a truth-table map into
$2^\N$. Suppose that for some $\ell$ the prefix $p(X)\up\ell$ differs
from $p_i(X)\up\ell$ for every old guide $i$ and every $X\in P$.
There is a condition $(P',S')$ with $P'\subseteq P$ whose list appends
$p$ with cutoff $\ell$. There is an infinite computable set $I$ such
that for every $X\in P'$,
\begin{equation}\label{eq:read}
       \pi_n\big(\Fol(X,p(X))(n)\big)=X\up n
                                 \qquad(n\in I).
\end{equation}
In particular $\Fol(X,p(X))$ computes $X$ throughout $P'$.
\end{proposition}

We first prove the finite counting lemma used to combine possible
obstructions. Partition $[r,t)$ into successive pieces, with an
ordinary array on each. Designate $M$ pieces as \emph{trials}. Let
$M\geq K\geq2$, and suppose the covering numbers are greater than $K$
on all pieces and greater than $K+1$ on trials. Denote the ordinary
array of trial $j$ by $\LL^{(j)}$. For $1\leq j\leq M$ let $\DD^j$
be the composition using the ordinary arrays everywhere except on
trial $j$, where we use $\CC_K(\LL^{(j)})$. By \eqref{eq:filter},
$\DD^j$ is contained in the all-ordinary composition.

\begin{lemma}[Disjoint trials]\label{lem:trials}
For $w\in\WW_r$ let
\begin{equation}\label{eq:few}
        \AArr_w=\big\{U\subseteq\Omega_{w,t}:
                     |\{j:U\notin\DD^j_w\}|<K\big\}.
\end{equation}
Then $\AArr$ is contained in the all-ordinary composition and
$N(\AArr_w)>K$. If $M\geq2^rK$, any choice of requests
$U_w\in\AArr_w$ at no more than $2^r$ starting words has a common $j$ for
which $U_w\in\DD^j_w$ at all those words.
\end{lemma}
\begin{proof}
The family is upward closed, contains the full set and omits the
empty set. A member belongs to at least one $\DD^j_w$, which proves
the inclusion. The last assertion follows because the union of the
exceptional sets of indices has size at most $2^r(K-1)<M$.

Suppose $s\leq K$ sets $U_1,\ldots,U_s$ outside $\AArr_w$ cover
$\Omega_{w,t}$. Each fails at least $K$ tests. Choose successively
\emph{distinct} $j_1,\ldots,j_s$ such that
$U_i\notin\DD^{j_i}_w$.

Work backwards through the pieces, replacing each $U_i$ at every step
by its predecessor set for the corresponding factor of $\DD^{j_i}$.
We claim that the sets still cover at each step. Fix any word extending $w$ at the start of the piece. The current sections cover its endpoint space.
If all tests on this piece are ordinary, some section is positive by
the covering bound. Otherwise exactly one test is exceptional, because
the indices $j_i$ are distinct. If none of the other sections is
positive, the complement of the exceptional section is covered by at
most $K-1$ ordinary-small sets. The exceptional section therefore
passes its co-large test. This proves the claim.

After the last backward step the sets cover the single word $w$.
By the definition of composition, $U_i\in\DD^{j_i}_w$ for some $i$,
a contradiction.
\end{proof}

The two parts of the lemma use the trial indices in different ways.
Distinct indices protect the covering number. A single common index
allows one continuation to meet all requests at a history.

\begin{proof}[Proof of Proposition~\ref{prop:activate}]
Pass to a tail where all the enabling tests for the enlarged list are
available. Split the fresh levels there computably into two infinite
sets $I_0,I_1$, for example by alternating them.

\step{The enlarged grid}
On every block adjoin $p$, giving it as reference the current ordinary
array of that block. Keep the grade, ordinary array and old references.
On levels in $I_0$ impose \eqref{eq:code} above every word special for
$p$. Make no other restriction on the extensions. This gives a grid
$S^+$ on the same boundaries. Indeed, words newly special were ordinary
for the old list, and their new requests are allowed by
\eqref{eq:filter}. On the coding levels use Lemma~\ref{lem:fresh}.
The levels in $I_1$ remain fresh.

It suffices to show that $P$ has room for some tail of $S^+$. By
Lemma~\ref{lem:obey} we can then impose obedience to that entire tail.
The guide $p$ is enabled on $P$, so \eqref{eq:read} holds on the
corresponding tail of $I_0$. To compute row $m$ from the path, use
the first such $n>m$ and read row $m$ of the decoded history.

\step{Failed trials}
If no tail works, arbitrarily far out there is a demand $Y$ on $S^+$
such that $P\cap\good(Y)=\varnothing$. Call this a failed trial.
On its interval let $X$ be the old composite, with ordinary array
$\LL$ and old references $\RR_i$. Then
\begin{enumerate}
\item $E_h(Y)\subseteq E_h(X)$ for every starting history $h$,
\item the ordinary array $\widetilde{\LL}$ of $Y$ is contained in
$\LL$, and its references for old guides are exactly $\RR_i$,
\item the reference of $Y$ for the new guide is exactly $\LL$.
\end{enumerate}
These facts follow by composing the enlarged blocks and using the
definition of refinement. The equality in the third assertion is the
reason for keeping reference arrays fixed.

Choose an old fresh level $r$ on this tail and put
\[
             k=G_r,\qquad b=b_{r,k},\qquad
             K=B_{r,k}-1,\qquad M=2^rK .
\]
Choose $M$ disjoint failed trials starting strictly after $r$, each
beyond the preceding one. Let $t$ end the last trial. Partition
$[r,t)$ into the trial intervals and the nonempty gaps, using the
old composite on each piece. These ordinary arrays meet the hypotheses
of Lemma~\ref{lem:trials}. In fact, at a trial starting at $u>r$,
even $b_{u,0}>K+1$. In particular, on trial $j$,
\begin{equation}\label{eq:switch}
     \CC_K(\LL^{(j)})\subseteq\widetilde{\LL}^{(j)} ,
\end{equation}
by \eqref{eq:filter} applied to the ordinary array of the failed
demand and that of the old composite.

\step{A demand on the old grid}
Use grade $k$, the old composed references and the ordinary array
$\AArr$ of \eqref{eq:few}. At each $h\in\HH_r$, take the union over
$j$ of the extensions obtained by using the failed demand on trial
$j$ and the old composites on all other pieces. They are all old
extensions. Lemma~\ref{lem:trials} gives the ordinary inclusion and
the covering bound $K+1=B_{r,k}$. It remains to verify the product
condition for the old list.

Fix $h$ and a product of requests. Choose a common $j$ for the at
most $2^r$ ordinary starting words by Lemma~\ref{lem:trials}. We
show how to realize the product using the $j$th alternative of the
union. For each word keep track of the status of its ancestor at
depth $r$.

\begin{itemize}
\item For an initially ordinary word, propagate the request backwards
using the factors of $\DD^j$. On all pieces except trial $j$, these
are ordinary requests, valid by \eqref{eq:permanent} for the old list.
On trial $j$ the requests are in $\CC_K(\LL^{(j)})$. They are valid
at words still ordinary by \eqref{eq:switch}. They are also valid
at words special for $p$, because the new reference is
$\LL^{(j)}$ and the parameter there is at least $K$.
\item For a word initially special for $i$, use the co-large arrays
of the old references for $i$ throughout, with parameter $b$.
Lemma~\ref{lem:compose}\ref{comp:co} permits this propagation.
A descendant cannot be special for $p$ even on the selected trial.
Its address agrees with $p_i$ through length $\ell$ by the choice
of the tail, and whenever $p$ is enabled it differs from $p_i$
within that length. Hence the descendant is special for $i$ or
ordinary. The requests are valid in the former case by the unchanged
references and in the latter by \eqref{eq:filter}.
\end{itemize}

These verifications apply to every intermediate history, including
ones outside $P$. Proceeding forwards through the pieces, apply the
product condition on each piece to the predecessor requests just
calculated. Each application leaves valid sections at every word
actually reached. The resulting extension meets the original product
and belongs to the specified union.

We have constructed a demand on $S$. Room gives a member of $P$
obeying it. This member obeys one of the failed trials, contrary to
their choice.
\end{proof}

\section{Separating equal-output fibers}\label{sec:separate}

Fix a truth-table map $\Gamma$ into $2^\N$. For minimality it will
suffice to separate histories whose sets of words are disjoint.
The following argument gives a computable constant output if even
one such separation is impossible.

\subsection*{A single pair}
Fix a condition $(P,S)$ and a demand $X$ on $[r,s)$ of grade $k+1$.
Fix $h_0,h_1\in\HH_r$ with $V(h_0)\cap V(h_1)=\varnothing$.
A \emph{candidate} is obtained by extending $X$ to a later boundary
$t>s$ with unchanged blocks of $S$ and refining the composition to a
single block $Y$ of grade $k$. Set
\[
              P_i(Y)=P\cap[h_i]\cap\good(Y)\qquad (i=0,1),
\]
where $[h]$ is the cylinder of assignments extending $h$. We seek a
candidate with
\begin{equation}\label{eq:separate}
            \Gamma[P_0(Y)]\cap\Gamma[P_1(Y)]=\varnothing .
\end{equation}
This includes the case of an empty side. Dovetail over all candidates $Y$
the semidecision procedures for emptiness of the effectively closed
class of pairs in $P_0(Y)\times P_1(Y)$ with equal outputs.

\begin{lemma}\label{lem:stall}
If no candidate satisfies \eqref{eq:separate}, there is a computable
real $W$ such that $P\cap\Gamma^{-1}\{W\}$ has room for the tail of
$S$ starting at $s$.
\end{lemma}
\begin{proof}
For any two candidates $Y,Z$ we have
\begin{equation}\label{eq:cross}
             \Gamma[P_0(Y)]\cap\Gamma[P_1(Z)]\ne\varnothing .
\end{equation}
Indeed, append unchanged blocks to reach a common boundary and use
Lemma~\ref{lem:merge}. The resulting candidate must admit an
equal-output pair, which gives \eqref{eq:cross}.

Call a clopen test $C\subseteq 2^\N$ \emph{decided positively} if
$\Gamma[P_1(Z)]\subseteq C$ for some candidate $Z$. Then for
\emph{every} candidate $Y$ some member of $P_0(Y)$ has output in $C$,
by \eqref{eq:cross}.

For each $m$, find a candidate on which the $m$th output bit is
constant on all allowed extensions of $h_1$. To do so extend beyond
the use of the bit and apply Lemma~\ref{lem:color}. This finite
search computes a bit $W(m)$. The test for equality to that bit at
coordinate $m$ is decided positively.

The positively decided tests are closed under intersections. For two
such tests $C,D$, color extensions by the pair of truth values of
$C,D$ on their outputs, going beyond both uses first.
Lemma~\ref{lem:color} gives a single candidate making this pair
constant above each history. On side zero, each test holds somewhere
by \eqref{eq:cross}, so the constant vector there is $(1,1)$. The
equal-output pair for this candidate transfers this vector to side
one. Thus $C\cap D$ is decided positively. In particular each
cylinder $[W\up m]$ is decided positively. The argument for
intersections always starts again with $X$, so it uses just one grade
regardless of $m$.

Let $U$ be any demand on the tail from $s$. Compose $X$ with the gap
up to $U$ and with $U$ itself, omitting an empty gap, then lower the
grade to $k$. This is a candidate $Y$ imposing $U$. For every $m$
some member of $P_0(Y)$ agrees in output with $W$ through length $m$.
Compactness gives one member with output $W$, proving room.
\end{proof}

\begin{proposition}[Separation]\label{prop:separation}
From any condition $(P,S)$ one can pass to a condition with the
same guide list and class $P'\subseteq P$ on which either $\Gamma$ is constant with computable value, or there
are computable $m,u$ with $m(i)\geq i$ such that, for all $X,X'\in P'$
and all $i$,
\begin{equation}\label{eq:resolve}
 \Gamma(X)\up u(i)=\Gamma(X')\up u(i)
 \ \Longrightarrow\
 V(X\up m(i))\cap V(X'\up m(i))\ne\varnothing .
\end{equation}
In the latter case two members with equal output share a path.
\end{proposition}

\begin{proof}
Suppose no condition with this guide list and class contained in
$P$ gives a computable constant output.
At a fresh level $r$ start with its fresh block as $X$. Process in
turn all ordered pairs of histories at depth $r$ with disjoint word
sets. For each pair replace $X$ by a candidate satisfying
\eqref{eq:separate}, using the original $P$ and $S$ throughout. Such
a candidate exists by Lemma~\ref{lem:stall}, since otherwise the
constant fiber there would give a condition. The new block enforces
all the earlier restrictions. At most $H_r^2$ grades are spent, and
we started with $H_r^2+1$.

For the final demand on this interval, equality of outputs implies
intersection at depth $r$. A finite prefix of the outputs already
suffices. Indeed, the closed classes of pairs in $P^2$ obeying the demand
with disjoint word sets at $r$ and agreeing in output up to length
$v$ decrease to the empty class as $v$ increases. A successful $v$
can be found by effective compactness.

Repeat this procedure on disjoint intervals, reserving a fresh level
between successive intervals. At repetition $i$ let $m(i)$ be the
starting level, chosen at least $i$, and $u(i)$ the prefix length
found above. Under our supposition all searches terminate, and their
outputs are computable. Lemma~\ref{lem:obey} imposes all demands
together. For two members with the same output the intersection of
their trees is finitely branching and has arbitrarily long words by
\eqref{eq:resolve}. It therefore has a path.
\end{proof}

\begin{corollary}\label{cor:path}
Suppose a legal hyperimmune-free assignment $A$ satisfies property~\ref{req:fiber}. Every noncomputable $W<_T A$ computes a path of
$T_A$.
\end{corollary}
\begin{proof}
Write $W=\Gamma(A)$, and take the class $P$ given by \ref{req:fiber}.
The fiber $P\cap\Gamma^{-1}\{W\}$ is effectively closed relative to
$W$ and contains $A$. If it were a singleton then $A\T W$.
Lemma~\ref{lem:common} now gives a common path computable from $W$.
\end{proof}

\section{Diagonalization on ordinary paths}\label{sec:marker}

We now use the marker $z_n$ to prevent unwanted computations of the
assignment. The idea of coloring leaves by the values of computations
occurs in Lewis's proof of cupping for PA degrees
\cite[\S3]{LewisHIF}. Here we need to preserve paths computing the
assignment along the guides. We therefore restrict the colors only
above ordinary words.

Let $\varphi_e=\Phi_e^\varnothing$ and let $z(X)$ be the function
$n\mapsto z_n(X)$. For a given list of guides, whether $Y\up n$ is
ordinary is evaluated at $X\up n$.

\begin{lemma}[Marker]\label{lem:marker}
Let $n$ be any fresh level in a condition $(P,S)$. There is a
condition with the same guide list and class $P'\subseteq P$ such
that for all $X\in P'$ and $e\leq n$,
\begin{enumerate}
\item if $\varphi_e(n)\downarrow$, then $\varphi_e(n)\ne z_n(X)$,
\item if $Y\in[T_X]$, $Y\up n$ is ordinary and
$\Phi_e^Y(n)\downarrow$, then $\Phi_e^Y(n)\ne z_n(X)$.
\end{enumerate}
\end{lemma}

\begin{proof}
Let $P'$ be the subclass defined by the two assertions. A violation
has a finite witness. In the second assertion a finite path word
suffices since every word present in the labeled tree extends to an
infinite path. Thus $P'$ is effectively closed. We prove that it has
room for the unchanged tail of $S$ starting at $n+1$.

Fix any demand on that tail and, for now, a stage bound $s$ on the
computations in the two assertions. Compose from $n$ to a boundary
$t$ beyond the demand and the uses of the bounded computations,
incorporating the demand and filling gaps with unchanged blocks.
Take $t\geq s$ in the label presentation. The first block is fresh,
so the composite has grade $G_n$. Write $\LL$ for its ordinary
array, $\mu_w=\mu_{\LL_w}$ and $B=B_{n,G_n-1}$.

For each $w\in\WW_n$ color $\Omega_{w,t}$ by the vector of stage-$s$
answers of the programs $\Phi_e$ for $e\leq n$ on input $n$, using
the endpoint word as oracle. Record a blank for no answer or a
value outside $Z_n$. There are at most $F_n$ colors. By subadditivity
and $B_{n,G_n}>F_nB$, some cell $C_w$ satisfies
$\mu_w(C_w)\geq B$. Choose one such cell for each $w$ and set
\[
                   \LL'_w=\{U:U\cap C_w\in\LL_w\}.
\]
This subfamily has covering number at least $B$, since any cover by
sets small for $\LL'_w$ induces a cover of $C_w$ by sets small for
$\LL_w$.

For $h\in\HH_n$ choose $z(h)\in Z_n$ avoiding the stage-$s$ answers
of the $\varphi_e(n)$ for $e\leq n$ and every nonblank entry of the
chosen vectors at $w\in V(h)$. At most $(n+1)(2^n+1)$ values are
excluded, one fewer than $|Z_n|$. Keep just those extensions above
$h$ with marker $z(h)$ at row $n$ and with all the descendants of
each word ordinary at $h$ in its cell $C_w$. There is no cell
restriction at special words.

Together with $\LL'$ and the original composed references these
extensions form a refinement of grade $G_n-1$. To see this, intersect
each ordinary request with its cell. These are valid ordinary requests
for the composite. The special requests are also valid at the old
grade. In the proof of Lemma~\ref{lem:blockcomp}, the first step
may prescribe $z(h)$ by Lemma~\ref{lem:fresh}. All later blocks
satisfy the product condition at \emph{every} intermediate history,
including the one with this marker. This proves the required product
condition.

Room for $S$ now gives a member of $P$ obeying the fixed tail demand
and both assertions through stage $s$. As $s$ increases, the classes
defined by these bounded assertions and the fixed demand are nested
and closed. The cells, markers and witnessing refinements need not be
the same for different $s$. Compactness gives a member of $P'$
realizing the demand.
\end{proof}

\section{The construction}\label{sec:assembly}

Choose a sequence $(q_j)_{j\in\N}$ of all truth-table maps from
assignments to binary reals. We use each map both as an output and
as a possible address. This listing need not be computable. Each of
its entries is an ordinary computable table procedure.

A stage consists of a condition, a length separating the guides in
pairs throughout its class, and, for each guide, a computable sequence
of coding levels as in \eqref{eq:read}. Start with the initial
condition of Section~\ref{sec:room} and length zero. Let $P_j$ and
$L_j$ denote the incoming class and ordered guide list at stage $j$.
The list $L_j$ has at most $j$ members. Its entries keep their
indices when we extend it.

\subsection*{Stage \texorpdfstring{$j$}{j}}
Carry out the following operations, retaining all restrictions made
on the class.
\begin{enumerate}
\item Apply Lemma~\ref{lem:bound} to $\Phi_j$. Apply
Proposition~\ref{prop:separation} to $\Gamma=q_j$.
\item Use Lemma~\ref{lem:closed} to compare $q_j$ successively with
the guides in $L_j$. If $q_j$ agrees with one of them on the resulting
class, take $L_{j+1}=L_j$. Otherwise plan to append $q_j$. Choose
$\ell_j\geq j$, at least the incoming separating length, so that all
maps of the proposed $L_{j+1}$ differ in pairs through length
$\ell_j$ on the current class. This is possible by compactness.
\item Choose a fresh level $n_j\geq\max\{j,\ell_j\}$ so late that
$\rho_i(n_j)\geq\ell_j$ for each $i$ in $L_j$. Apply
Lemma~\ref{lem:marker} at $n_j$ using \emph{only $L_j$}.
\item If $q_j$ is new, apply Proposition~\ref{prop:activate} to
append it with cutoff $\ell_j$. The separation chosen in the second
step still holds. Take the resulting class to be $P_{j+1}$ and its
separating length to be $\ell_j$.
\end{enumerate}
Every earlier decoding identity continues to hold on the smaller
class, even if its coding levels have since been incorporated into
larger blocks. At the end of the stage $q_j$ agrees with a guide in
$L_{j+1}$ throughout $P_{j+1}$.

Choose $A\in\bigcap_j P_j$ by compactness. It is legal and
hyperimmune-free by the bounding steps. In fact every total numerical
function computable from $A$ is given on $A$ by a truth table, using
the computable stage bounds. Since $z(A)\T A$ and
$z_{n_j}(A)\ne\varphi_j(n_j)$ whenever the latter is defined,
$A$ is noncomputable. The coding identities for the guides give
\ref{req:recover}, and Proposition~\ref{prop:separation} gives
\ref{req:fiber}.

\begin{lemma}\label{lem:fixed}
If $Y\in[T_A]$ and $\Phi_e^Y=z(A)$, the address of $Y$ is
$p_i(A)$ for a single guide $i$ already in $L_e$.
\end{lemma}
\begin{proof}
Let $D=\Rt(A,Y)$. For every $j\geq e$, the computation gives the
correct marker at $n_j$. By Lemma~\ref{lem:marker}, $Y\up n_j$
was special for some $i_j$ in $L_j$ when we chose that marker.
Consequently
\begin{equation}\label{eq:track}
                     D\up\ell_j=p_{i_j}(A)\up\ell_j.
\end{equation}
At the next stage $i_{j+1}$ belongs to $L_{j+1}$. Since
$\ell_{j+1}\geq\ell_j$, the two guides $i_j,i_{j+1}$ agree at $A$
through length $\ell_j$. But this length already separates every
pair in $L_{j+1}$, including the guide possibly added at stage $j$.
Thus $i_{j+1}=i_j$. As $\ell_j\geq j$, \eqref{eq:track} gives
$D=p_{i_e}(A)$.
\end{proof}

This is where the order of the last three operations matters. The
next guide participates in the separation before it gains an
exception to the marker requirement.

\begin{proof}[Proof of Theorem~\ref{thm:main}]
If $Y\in[T_A]$ and $A\T Y$, some $\Phi_e^Y$ computes $z(A)$, and
Lemma~\ref{lem:fixed} gives $Y=\Fol(A,p_i(A))\T A$. This proves
\ref{req:exclude}.

Suppose $W<_T A$ is noncomputable. By Corollary~\ref{cor:path},
there is a $Y\in[T_A]$ with $Y\T W$. The address $\Rt(A,Y)$ is
computable from $A$ and hence truth-table computable from $A$.
By \ref{req:recover}, $A\T Y\T W$, a contradiction. Thus
$\ad=\deg_T(A)$ is minimal.

For any $B>_T A$, use $B$ itself as the address of $Y=\Fol(A,B)$.
Then $Y\T B$ and $A\oplus Y\equiv_T B$. In particular $Y\nT A$.
By \ref{req:exclude}, $A\nT Y$, so $Y<_T B$. Its degree witnesses
cupping to $\deg_T(B)$, as required.
\end{proof}

\section{Consequences and control of the second jump}\label{sec:further}

We first record consequences for the witness just constructed. They
will hold for every witness obtained with the jump control below.

\subsection*{Paths and antichains}
For every $Y\in[T_A]$,
\begin{equation}\label{eq:tt}
        Y\T A\quad\Longleftrightarrow\quad
        Y\equiv_{\mathrm{tt}}A\quad\Longleftrightarrow\quad A\T Y .
\end{equation}
Indeed, if $Y\T A$ then its address is truth-table computable from
$A$, so $A\T Y$ by recovery. Exclusion gives the converse. Either
way both oracles are hyperimmune-free and the reductions can be made
truth-table. Computable addresses give paths of this degree in every
nonempty relatively open subset of $[T_A]$. By Lemma~\ref{lem:pair},
a path incomparable with $A$ cannot compute any other path in $[T_A]$.

\begin{corollary}\label{cor:antichain}
For each $\bd>\ad$ there is an infinite antichain strictly below
$\bd$ containing $\ad$, any two distinct members of which have
join $\bd$.
\end{corollary}
\begin{proof}
Let $B$ have degree $\bd$. For $i\in\N$ use the address $0^i1$
followed by $B$ to obtain a path $Y_i$. As in the proof of
Theorem~\ref{thm:main}, each $Y_i$ is strictly below $B$ and joins
$A$ to $B$. For $i\ne j$ the paths $Y_i,Y_j$ are distinct and
together compute $A$, hence also $B$. All these degrees are strictly
below the common pairwise join, so they are pairwise incomparable.
\end{proof}

\subsection*{Avoiding partial computable functions}
The next argument explains directly why the example is compatible
with Lewis's theorem on hyperimmune-free degrees.

\begin{proposition}\label{prop:avoid}
There is a total $f\T A$ agreeing with each partial computable
function on only finitely many inputs. In particular $\ad$ is
fixed-point-free.
\end{proposition}
\begin{proof}
Let $f(n)$ code the listed tuple at row $n$ together with its tag
$A\up n$. It does not include the marker at row $n$. Suppose a
partial computable function $\psi$ correctly guesses $f(n)$ for
infinitely many $n$. List all binary reals computable from $A$ as
$D_0,D_1,\ldots$, without requiring an effective listing.

For each $n\geq1$ forbid at most two addresses of length $n+1$.
Forbid $D_{n-1}\up(n+1)$. Also, if $\psi(n)$ codes a different
listed tuple with its correct tag, forbid any address whose actual
label at row $n$ lies in that tuple. By Lemma~\ref{lem:sparse}\ref{inc:pair}
and distinctness within a row, this adds at most one address. At
length one both strings survive. At each successive length at least
four immediate extensions of surviving strings lose at most two
members. By compactness there is a $D$ avoiding all the forbidden
prefixes, and $D\nT A$.

Put $Y=\Fol(A,D)$. To compute row $m$ of $A$ from $Y$, dovetail
$\psi(n)$ for $n>m$ until we see a listed tuple with its correct tag
that contains $Y(n)$. The infinitely many correct guesses ensure
success. Our choice of $D$ excludes a wrong tuple, so its tag gives
the required row. Thus $A\T Y$. By exclusion $Y\T A$, whence
$D=\Rt(A,Y)\T A$, a contradiction.

Apply the result to $\psi(n)=\varphi_n(n)$. Changing finitely many
values of $f$ yields a diagonally nonrecursive function $g\T A$,
that is, $g(n)\ne\varphi_n(n)$ whenever the latter is defined.
Mapping $n$ to an index for the constant function with value $g(n)$
gives a fixed-point-free function computable from $A$.
\end{proof}

\subsection*{Perfect trees}
A perfect tree is \emph{pointed} if every path computes the tree.
A degree is a \emph{tree basis} if every perfect tree it computes has
a pointed perfect subtree computable in that degree. A degree is
\emph{perfectly cone avoiding} if it computes a perfect tree with no
path computing a representative of the degree
\cite[Definitions~6.1 and~9.5]{LP}.

\begin{corollary}\label{cor:trees}
The degree $\ad$ is neither a tree basis nor perfectly cone avoiding.
Every perfect tree computable in $\ad$ has a path of degree $\ad$,
but $T_A$ has no perfect subtree all of whose paths compute $A$.
\end{corollary}

\begin{proof}
By \eqref{eq:tt} only countably many paths of $T_A$ compute $A$.
Every perfect subtree has uncountably many paths. If a pointed perfect
subtree $S$ of $T_A$ were computable in $A$, take a path $Y$ computable
in $S$ by successively extending nodes. Then $Y\T A$, so
$A\T Y\T S$. Pointedness would make every path of $S$ compute $A$,
which is impossible.

The assertion about arbitrary perfect trees computable from $A$ follows
from Lewis's theorem \cite{LewisTree} and minimality. For a computable
perfect tree code $A$ by successive choices between incompatible
extensions. For a noncomputable one Lewis's theorem supplies a
noncomputable path computable from the tree. Its degree must be $\ad$.
This also rules out perfect cone avoidance.
\end{proof}

Thus the question following Question~1.4 in Lewis \cite{LewisTree}
has a negative answer, even if the perfect subtree is allowed to be
arbitrary. The corollary and Theorem~\ref{thm:main} also answer
Questions~12.2 and~12.3 of Lewis-Pye \cite{LP} negatively. The
cupping property can hold for a degree which is not perfectly cone
avoiding.

\subsection*{A direct branch argument}
For completeness we give the argument for the branch assertion used
in the formalization. It adapts the partial coloring of Lewis
\cite[Lemma~2.5]{LewisTree} to Proposition~\ref{prop:avoid}. This also
handles the convention of \cite{LewisTree} that a perfect set of
nodes $T$ can omit intermediate prefixes. We require $T$ to be
nonempty and each of its nodes to have two incompatible extensions
in $T$. The branch we construct has arbitrarily long prefixes in $T$.

Fix such a $T\T A$. Suppose every branch of $T$ computable from $A$
is computable. Let $K$ be a computable upper bound for the function
$f$ of Proposition~\ref{prop:avoid}. There is a strictly increasing
computable $g$ such that every node in $T$ of length at most $g(k)$
has two incompatible extensions in $T$ of length at most $g(k+1)$.
Indeed, given a length bound, $A$ can search for such extensions for
each of the finitely many relevant nodes and take the maximum length.
Bound this function by a computable one and iterate, increasing the
argument at each step.

Put $t_k=g(2k)$ and $s_k=g(2k+1)$. From a node with length in
$[t_k,s_k]$ we can reach a node with length in $[t_{k+1},s_{k+1}]$
while avoiding one prescribed prefix of length $t_{k+1}$. First use
the split by length $t_{k+1}$ and take an extension incompatible
with the prefix. If still too short, repeatedly extend until the
length first reaches or exceeds $t_{k+1}$, using the bound
$s_{k+1}$ for these extensions.

Define a partial oracle procedure $\Theta^Y(n)$ as follows. For this
input let $b_i=n+i(K(n)+2)$. Search pairs $(i,s)$ in a fixed computable
order of type $\omega$ until $\varphi_i$ has converged by stage $s$
on all arguments below $t_{b_{i+1}}$ and agrees with $Y$ through
length $t_{b_i}$. Return the largest $a\leq K(n)$ for which agreement
holds through length $t_{b_i+a}$. This procedure is total on every
computable $Y$.

We claim that above any node of $T$ and for arbitrarily large $n$
there is a finite extension in $T$ forcing $\Theta^Y(n)=f(n)$.
Choose above the node an $A$-computable branch $Z$ meeting every
sufficiently late length interval $[t_k,s_k]$, by the extension
argument just given. By hypothesis $Z$ is computable. Let $i$ be its
least index. For sufficiently large $n$ every smaller index either
fails to converge somewhere below $t_n$ or disagrees with $Z$ below
$t_n$. Fix such an $n$ and a stage $s$ witnessing the required
convergences for $i$.

Follow $Z$ to a node in the interval with index $b_i+f(n)$, then
split away so as to disagree by length $t_{b_i+f(n)+1}$. This forces
the correct color for index $i$. No smaller index can qualify.
For the finitely many indices $j>i$ occurring in pairs earlier than
$(i,s)$, avoid their length-$t_{b_j}$ prefixes whenever defined.
There is at most one such prefix per index. The transitions into
the intervals indexed by $b_j$ are distinct and are still ahead,
since $b_i+f(n)+1<b_{i+1}$. Continue far enough to decide every
earlier test. The first successful pair must now have index $i$,
which proves the claim.

Using $A$, we can search for such a finite extension and input beyond
any given bound by testing finite computations. Iteration produces
an $A$-computable branch $Y$ with $\Theta^Y(n)=f(n)$ infinitely
often. Then $Y$ is computable by hypothesis, contradicting
Proposition~\ref{prop:avoid}. Thus there is a noncomputable branch
below or equivalent to $A$, and minimality gives the asserted degree.

\subsection*{Prescribing the second jump}
The case distinctions in the construction need not be effective.
For jump control we search for a description of a successful stage
together with witnesses for its properties. In particular we will
never need to decide whether \emph{some} subcondition with computable
constant output exists.

\begin{proof}[Proof of Theorem~\ref{thm:jump}]
Choose $D\in2^\N$ of degree $\dd\geq\zero''$. The set of indices for
total procedures returning well-formed binary truth tables is
$\Pi^0_2$, so we may take $(q_j)$ to be $\varnothing''$-computable
as a sequence of indices. Every individual table procedure is still
computable without an oracle.

\step{Names for stages}
Use finite codes for the data of a stage in Section~\ref{sec:assembly}.
Include an index enumerating the open complement of its class $P$,
indices for the computable grid boundaries and blocks, and a computable
function $F$ with $F(k)\geq k$ a fresh level for each $k$. Include
all guide indices and cutoffs, the separating length, and for each
guide $i$ an index of a computable function $c_i$ with $c_i(m)>m$
such that for every $X\in P$, writing $n=c_i(m)$,
\[
                       \pi_n(\Fol(X,p_i(X))(n))=X\up n .
\]
These witnesses exist by Proposition~\ref{prop:activate} and are
preserved by restriction. Require each guide to be enabled throughout
the class.

Validity of a name is decidable by $\varnothing''$. First check
totality of every proposed computable procedure, a $\Pi^0_2$ test.
After this check the validity of the grid data and the supply of
fresh levels are universal tests on finite computations. Say a finite
history is \emph{live} if its cylinder meets $P$. Liveness is decidable
by $\varnothing'$ by effective compactness. Legality, obedience,
enabling, separation of the guides and the displayed coding identities
are universal tests on live prefixes, taking prefixes long enough for
the relevant tables. Room says that for each finite demand some one
of its finitely many allowed terminal histories is live. These tests
are universal with $\varnothing'$-decidable matrices and are therefore
decidable by $\varnothing''$.

\step{Witnesses for a transition}
Given the incoming name at stage $j$, first require the new class to
have marker $D(j)$ at the incoming fresh level $F(0)$. This is
possible by Lemmas~\ref{lem:fresh} and~\ref{lem:obey}, after which
we can use the tail beyond $F(0)$ for all the usual stage operations.
Search for a valid next name, with class $P'$, and the following
additional data and properties.
\begin{enumerate}
\item $P'\subseteq P$, the guide list extends the old one by at most
one entry, and the separating length $\ell_j$ is at least $j$ and
the incoming length. A specified guide agrees with $q_j$ on $P'$.
The prescribed bit is present throughout $P'$.
\item A specified $n_j\geq\max\{j,\ell_j\}$ makes the first $\ell_j$
bits of every old guide available. Both conclusions of
Lemma~\ref{lem:marker} hold on $P'$ at $n_j$ for the old list.
\item For $\Phi_j$ give either a divergence input or an index of a
computable stage bound as in Lemma~\ref{lem:bound}, valid on $P'$.
\item For $q_j$ give either an index for a computable constant output
or indices for $m,u$ witnessing \eqref{eq:resolve} on $P'$.
\end{enumerate}
All these requirements are decidable by $\varnothing''$ on the
proposed data. For inclusion, no cylinder enumerated into the
complement of $P$ may be live in $P'$. Violations of the marker
requirements have finite witnesses. The bounds and the constant
output are checked at each input on sufficiently long live histories,
and divergence is checked at every finite stage. For
\eqref{eq:resolve} use pairs of live histories of a length sufficient
for both the specified level and the output use. As before, verify
totality of the proposed programs first.

A successful transition exists by the preceding construction with
the extra bit written first. Choose the first successful code in a
fixed effective ordering. Only the recorded properties of successive
stages were used in Section~\ref{sec:assembly}, so any $A$ in the
nested intersection has all the required properties.

\step{Computing in both directions}
From $D$ we can run the construction since $\varnothing''\T D$.
The third item tells us whether $\Phi_j^A$ is total. Thus
$A''\equiv_T\Tot^A\T D$, where $\Tot^A=\{j:\Phi_j^A\text{ is total}\}$.
Here we use the usual $\Pi^0_2(A)$-completeness of totality. Explicitly,
a halting computation in $A'$ has a finite transcript with witnesses
to its positive oracle answers and universal checks relative to $A$
for its negative answers. Its existence has the form
$\exists u\,\forall v\,R^A(u,v)$ with $R^A$ decidable in $A$.
The negation is totality of the program searching on input $u$ for
a $v$ refuting $R^A(u,v)$.

Conversely, $A\oplus\varnothing''$ reconstructs the stages from the
fixed initial name. The incoming name specifies $F(0)$ before the
choice of the next stage. Read $D(j)$ at that location in $A$, then
perform the identical search for the next name. Induction yields
\[
                 D\T A\oplus\varnothing''\T A''\T D .
\]
This proves Theorem~\ref{thm:jump}.
\end{proof}

\section{The Lean formalization}\label{sec:lean}

We formalized Theorems~\ref{thm:main} and~\ref{thm:jump} in
Lean~4 \cite{Lean} with mathlib \cite{mathlib}. The code is available~at
\begin{center}
\small\expandafter\url\expandafter{\YatesRepository}
\end{center}
\noindent
This section describes commit
\href{\YatesRepository/tree/c769f14b115a1cf8fa82bd346d669f08697ecfb4}{\code{c769f14b115a}}.
The main theorem is in \code{Yates/Yates.lean}.
In the namespace \code{Yates},
\code{main} asserts the existence of an atom which is hyperimmune-free
and has the cupping property. The declaration \code{yates} gives an
atom with no strong minimal cover, and \code{negative\_answer} proves
the negation of the universal assertion in Yates's question.

\subsection*{The statement on sets}
Mathlib defines Turing reducibility on partial numerical functions.
The project takes the ordinary degrees to be the range of the degrees
of total characteristic functions in this order. Every total
numerical function has a degree in this range, by coding its graph
as a set. The least degree is represented by the empty set, and
pointwise pairing realizes the join.

To check the interpretation directly, let $R(X,Y)$ denote mathlib's
\code{TuringReducible} applied to the total functions
$n\mapsto\code{Part.some}\,(\chi_X(n))$ and
$n\mapsto\code{Part.some}\,(\chi_Y(n))$, with $\chi_X(n)=1$ for
$n\in X$ and $0$ otherwise. With all quantifiers ranging over
subsets of $\N$, the conclusion of \code{Yates.yates\_sets} is
\[
\begin{aligned}
 \exists A\ \big[&\neg R(A,\varnothing)\\
   &{}\land \forall X\,\big(R(X,A)\ \longrightarrow\
                       R(X,\varnothing)\lor R(A,X)\big)\\
   &{}\land \neg\exists B\,\big(R(A,B)\land\neg R(B,A)\\
   &\hspace{63pt}{}\land
       \forall X\,((R(X,B)\land\neg R(B,X))\longrightarrow R(X,A))\big)\big].
\end{aligned}
\]
The separate file \code{Audit/Expected.lean} imports only
\code{Mathlib.Computability.TuringDegree} and defines this proposition
as \code{Audit.statement}. It also defines \code{Audit.stronger} for
the result with jump control, expressing joins by their least-upper-bound
property and the jump by the greatest degree of a domain of a partial
function recursive in the oracle. This specification requires the
greatest degree to be attained. The identification with the jump
used in the construction is proved in \code{JumpSpecification.lean}.

There is also a finite-oracle formulation in \code{YatesOracle.lean}.
A computable procedure on an input and a finite oracle string returns
zero to wait, or $k+1$ to report $k$. A reported answer must persist
on every extension, and on true oracle prefixes the procedure must
eventually report the correct answer at every input. The theorem
\code{FiniteOracle.reads\_iff} proves equivalence with $R$ for all
pairs of sets. The declaration \code{FiniteOracle.witnesses} gives
the incomparable cupping witnesses in this formulation.

\subsection*{Organization of the proof}
The formal construction uses total numerical functions for assignments
and paths, with a computable finite range at each coordinate. The
structure \code{Target} in \code{Paths.lean} collects six assertions.
The first three are legality, noncomputability, and the existence of
truth tables for all total functions computable in the assignment.
The remaining fields \code{handles}, \code{recover} and \code{exclude}
are the common-path, recovery and exclusion requirements of
Section~\ref{sec:intro}. The proofs of \code{Target.minimal} and
\code{Target.cups} use this interface. The theorem \code{assembly}
takes bounding and separation as hypotheses, and \code{exists\_target}
discharges both of them.

\begin{center}
\small
\begin{tabular*}{\linewidth}{@{\extracolsep{\fill}}lll@{}}
\toprule
Section & Argument & Selected Lean modules\\
\midrule
\ref{sec:labels} & Incidence and common paths & \code{Sparse}, \code{Levels}, \code{Paths}\\
\ref{sec:requests}--\ref{sec:blocks} & Requests and composition & \code{Pull}, \code{Cover}, \code{Guides}, \code{Blocks}\\
\ref{sec:color} & Color decision and merging & \code{Color}\\
\ref{sec:room} & Room and bounding & \code{Grid}, \code{Condition}, \code{Batch}, \code{Bound}\\
\ref{sec:activate} & Disjoint trials and recovery & \code{Trials}, \code{Upgrade}, \code{Activate}\\
\ref{sec:separate} & Equal-output pairs & \code{Site}, \code{Separate}\\
\ref{sec:marker}--\ref{sec:assembly} & Markers and the final assignment & \code{Marker}, \code{Stages}, \code{Degrees}\\
\ref{sec:further} & Branches and avoidance & \code{Avoidance}, \code{PathColor}, \code{ColorDensity}\\
\ref{sec:further} & Names and jump control & \code{Frame}, \code{StepTests}, \code{Run}, \code{Further}\\
\bottomrule
\end{tabular*}
\end{center}

In Lean a single set of endpoints represents the entire product of
requests in \eqref{eq:product}. It is their union, since the cones at
a fixed depth are disjoint. The two counts in Lemma~\ref{lem:trials}
are \code{common\_norm} and \code{shared\_index} in \code{Trials.lean}.
The four-color argument in Lemma~\ref{lem:stall} is \code{Site.Stall.inter}.
Lemma~\ref{lem:fixed} is \code{Stage.fixed\_guide}.

In the jump argument \code{StepData.selection} chooses a transition
with its witnesses. The reductions are proved in
\code{Construction.totality\_tr} and \code{Construction.read\_back}.
Theorem~\ref{thm:jump} is \code{Yates.prescribed\_jump}. Its set
version is \code{Yates.SetForm.extended\_sets}.

\subsection*{Reproducing the checks}
The project pins Lean~4.21.0 and mathlib revision
\href{https://github.com/leanprover-community/mathlib4/tree/308445d7985027f538e281e18df29ca16ede2ba3}{\code{308445d79850}}.
From the directory containing \code{lakefile.toml}, run
\begin{quote}
\small
\begin{verbatim}
lake exe cache get
lake build
lake env lean Check.lean
lake env lean CheckFurther.lean
lake env lean ReplayFurther.lean
lake env lean -s 131072 --run FromEmpty.lean
\end{verbatim}
\end{quote}
The distributed \code{Verification-log.txt} records a kernel replay
of 2,545 declarations from 58 project modules including the supplement.
The only axioms reported are \code{propext}, \code{Classical.choice}
and \code{Quot.sound}. The last command starts with an empty kernel
environment and rechecks the dependencies of the selected theorems
through Lean and mathlib. It then checks the proof terms of
\code{Yates.yates\_sets} and \code{Yates.SetForm.extended\_sets}
against \code{Audit.statement} and \code{Audit.stronger},
respectively. The scope of these checks is the formal statements and their
proof terms.

The SHA-256 digest of the single-file version \code{YatesFull.lean} is
\begin{center}
\small\ttfamily
5ca4dce5de2df0fb1c856c4e440b3b4694134b5be2f0847e161cf94836e412e0
\end{center}

\section*{AI Disclosure}
GPT-6.3 Astra was used in developing the proof and the accompanying
Lean formalization. GPT-6.3 Astra Pro was also used to organize, draft,
revise, and check the exposition and its correspondence with the Lean
formalization. The author is responsible for the mathematical content,
the references, and the decision to publish the paper and the code.
The precise scope of the formal development and its reproducibility
procedures are described in section~\ref{sec:lean}.


\begin{thebibliography}{99}
\bibitem{CGM}
M. Cai, N. Greenberg and M. McInerney,
\doi{10.1017/fms.2016.3}{DNR and incomparable Turing degrees},
Forum Math. Sigma \textbf{4} (2016), e7, 44 pp.

\bibitem{Lean}
L. de Moura and S. Ullrich,
\doi{10.1007/978-3-030-79876-5_37}{The Lean 4 theorem prover and programming language},
in \emph{Automated Deduction---CADE 28}, Lecture Notes in Computer
Science \textbf{12699}, Springer, Cham, 2021, 625--635.

\bibitem{Ish}
S. Ishmukhametov,
\doi{10.1515/9783110807486.81}{Weak recursive degrees and a problem of Spector},
in \emph{Recursion Theory and Complexity} (Kazan, 1997),
de Gruyter Ser. Log. Appl. \textbf{2}, de Gruyter, Berlin, 1999, 81--88.

\bibitem{KL}
M. Kumabe and A. E. M. Lewis,
\doi{10.1112/jlms/jdp049}{A fixed-point-free minimal degree},
J. Lond. Math. Soc. (2) \textbf{80} (2009), 785--797.

\bibitem{LewisHIF}
A. E. M. Lewis,
\doi{10.1112/blms/bdm083}{$\Pi^0_1$ classes, strong minimal covers and hyperimmune-free degrees},
Bull. Lond. Math. Soc. \textbf{39} (2007), 892--910.

\bibitem{LewisTree}
A. E. M. Lewis,
\doi{10.1090/S0002-9939-08-09345-3}{On a question of Slaman and Groszek},
Proc. Amer. Math. Soc. \textbf{136} (2008), 3663--3668.

\bibitem{LewisSurvey}
A. E. M. Lewis,
\doi{10.1017/CBO9780511605321.011}{Strong minimal covers and a question of Yates: The story so far},
in \emph{Logic Colloquium 2006}, Lecture Notes in Logic \textbf{32},
Cambridge University Press, Cambridge, 2009, 213--228.

\bibitem{LP}
A. E. M. Lewis-Pye,
\doi{10.3233/COM-170068}{The search for natural definability in the Turing degrees},
Computability \textbf{7} (2018), 189--235.

\bibitem{mathlib}
The mathlib Community,
\doi{10.1145/3372885.3373824}{The Lean mathematical library},
in \emph{Proceedings of the 9th ACM SIGPLAN International Conference
on Certified Programs and Proofs}, ACM, New York, 2020, 367--381.

\bibitem{Spector}
C. Spector,
\doi{10.2307/1969604}{On degrees of recursive unsolvability},
Ann. of Math. (2) \textbf{64} (1956), 581--592.

\bibitem{Yates}
C. E. M. Yates,
\doi{10.2307/2270517}{Initial segments of the degrees of unsolvability.
Part II: Minimal degrees},
J. Symbolic Logic \textbf{35} (1970), 243--266.
\end{thebibliography}
\end{document}